\documentclass{article}
\usepackage{arxiv}

\usepackage[utf8]{inputenc}
\usepackage[T1]{fontenc}
\usepackage[english]{babel}
\usepackage{amsmath, amssymb, amsthm}

\newtheorem{lemma}{Lemma}
\newtheorem{theorem}{Theorem}
\newtheorem{corollary}{Corollary}
\newtheorem{remark}{Remark}
\newtheorem{definition}{Definition}

\usepackage[justification=centering]{caption}

\usepackage{booktabs}
\usepackage{tikz}
\usetikzlibrary{arrows.meta, decorations.pathreplacing, positioning, shapes.geometric, patterns.meta}

\title{Statistics of Riemann Zeta Zeros on Special Anchor Gram Intervals}

\author{
 Kirill V.~Kapitonets \\
 Bauman MSTU, Graduate 1990\\
 MCC EuroChem\\
 Moscow\\
 Russian Federation\\
 \texttt{kkapitonets@live.com} \\
}

\begin{document}

\maketitle

\begin{abstract}
We investigate the empirical and asymptotic statistics of the distribution of nontrivial zeros of the Riemann zeta function relative to the grid of \emph{anchor points} $\bar{t}_k$, defined by $\theta(\bar{t}_k) = (k - \tfrac{3}{2})\pi$. Over a sample of the first $2.1 \times 10^6$ nontrivial zeros (partitioned into $42$ segments of $50\,000$ zeros each), we analyze the four-symbol symbolic dynamics of states $A_1, A_2, A_3, A_4$ for pairs of consecutive normalized deviations $(X_k, Y_k)$. We establish two symmetry laws for the empirical frequencies—a geometric symmetry ($\pi_2 = \pi_3$) and a combinatorial symmetry ($\pi_1 = \pi_4$) arising from the strict alternation of states in regular chains $A_4(A_3^*)A_1(A_2^*)A_4$. We show that the sign correlation of adjacent deviations $r = 1 - 4\pi_1$ is linked to the local variance $\sigma^2$ by the linear law $r = 3.21\,\sigma^2 - 0.176$ ($R^2 = 0.96$), and that shifting from Gram points $t_k$ to anchor points $\bar{t}_k$ explicitly isolates the systematic half-shift $-\tfrac{1}{2}$ absorbed into the remainder term in Korolev's formulation. Using Korolev's limit theorems on the distribution of zero deviations, we prove an asymptotic growth law for the mean length of special anchor Gram intervals, $\ell \sim \sqrt{\tfrac{1}{2}\log\log N}$, and demonstrate the fundamental indistinguishability of power-law and logarithmic variance trends on a finite observation range within the class of slowly varying functions.
\end{abstract}


\section{Introduction}
\label{sec:intro}

\begin{figure}[htbp]
\centering
\begin{tikzpicture}[>=Stealth, scale=1.0]
  \tikzset{
    statebox/.style={draw, rounded corners=3pt, minimum width=1.15cm, minimum height=0.68cm, font=\small\bfseries}
  }

  \node[statebox, fill=blue!8] (A4L) at (1.5, 0) {$A_4$};
  \node[statebox, fill=yellow!15] (A3) at (3.7, 0) {$A_3$};
  \node[statebox, fill=red!12] (A1) at (5.9, 0) {$A_1$};
  \node[statebox, fill=yellow!15] (A2) at (8.1, 0) {$A_2$};
  \node[statebox, fill=blue!8] (A4R) at (10.3, 0) {$A_4$};

  \draw[->, thick] (A4L) -- (A3);
  \draw[->, thick] (A3) -- (A1);
  \draw[->, thick] (A1) -- (A2);
  \draw[->, thick] (A2) -- (A4R);
  \draw[->, thick, bend right=28] (A4L) to (A1);
  \draw[->, thick, bend right=28] (A1) to (A4R);
  \draw[->, thick, loop above] (A3) to (A3);
  \draw[->, thick, loop above] (A2) to (A2);
\end{tikzpicture}
\caption{Graph of admissible one-step transitions between states and the regular chain $A_4\,(A_3^*)\,A_1\,(A_2^*)\,A_4$ generating a special anchor Gram interval~\cite{Kapitonets2026a}.}
\label{fig:states_graph}
\end{figure}
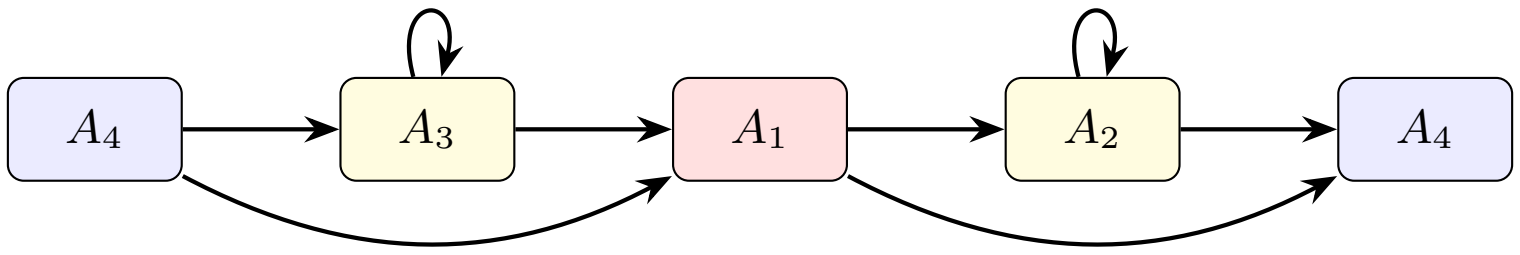

The classical study of the distribution of nontrivial zeros $\zeta(\tfrac{1}{2} + i\gamma_n)$ of the Riemann zeta function relative to the Gram points $t_n$ ($\theta(t_n) = (n-1)\pi$)~\cite{Gram1903, Titchmarsh1988} traditionally relies on the integer deviation $\Delta_n = m - n$, which quantifies violations of Gram's law~\cite{Korolev2012}. In a preceding paper~\cite{Kapitonets2026a}, the author constructed a deterministic combinatorial classification of pairs of consecutive counted zero ordinates $(\gamma_k, \gamma_{k+1})$ relative to \emph{anchor points} $\bar{t}_k$, defined by half-integer values of the Riemann--Siegel theta function $\theta(\bar{t}_k) = (k - \tfrac{3}{2})\pi$, identifying four states $A_1, A_2, A_3, A_4$ that form regular chains $A_4(A_3^*)A_1(A_2^*)A_4$ on special anchor Gram intervals (Fig.~\ref{fig:states_graph}).

The present article is devoted to the statistical and asymptotic analysis of this symbolic dynamics at large heights. Based on a computational experiment covering the first $2.1 \times 10^6$ nontrivial zeros~\cite{Odlyzko1987} ($42$ consecutive segments) together with M.~A.~Korolev's limit theorems~\cite{Korolev2012} on the moments and distribution of normalized zero deviations, we examine the frequency structure of states, the correlation mechanism of adjacent shifts, the role of centering at anchor points $\bar{t}_k$, and the asymptotic scaling law for the length of special anchor Gram intervals.

\section{Statistics of Ordinate Deviations Relative to an Anchor Interval}

Consider a pair of normalized quantities relative to the midpoint of the anchor interval $(\bar{t}_k, \bar{t}_{k+1}]$:
\begin{equation}
  X_k = \frac{\gamma_k - \bar{t}_k}{\bar{t}_{k+1} - \bar{t}_k} - 0.5,
  \qquad
  Y_k = \frac{\gamma_{k+1} - \bar{t}_{k+1}}{\bar{t}_{k+1} - \bar{t}_k} + 0.5,
  \label{eq:XY}
\end{equation}
where $\gamma_k$ is the $k$-th counted zero ordinate (with multiplicity).

The lines $x = -0.5$ and $y = 0.5$ partition the $(x, y)$-plane into four disjoint regions—the events $A_1, A_2, A_3, A_4$:
\begin{itemize}
  \item $A_1$: $x > -0.5$, $y \leq 0.5$ — the left ordinate lies strictly to the right of the left anchor point and the right ordinate lies at or to the left of the right anchor point, i.e., both ordinates lie inside the anchor interval;
  \item $A_2$: $x \leq -0.5$, $y \leq 0.5$ — both ordinates lie at or to the left of the respective anchor points;
  \item $A_3$: $x > -0.5$, $y > 0.5$ — both ordinates lie strictly to the right of the respective anchor points;
  \item $A_4$: $x \leq -0.5$, $y > 0.5$ — the left ordinate lies at or to the left of the left anchor point and the right ordinate lies strictly to the right of the right anchor point, i.e., both ordinates lie outside the anchor interval.
\end{itemize}

\begin{figure}[htbp]
\centering
\begin{tikzpicture}[>=Stealth, scale=1.0]
  \tikzset{
    anchorpt/.style={circle, fill=green!60!black, inner sep=1.9pt},
    grampt/.style={diamond, fill=blue!70!black, inner sep=1.9pt},
    zeropt/.style={circle, fill=red!80!black, inner sep=2.2pt}
  }

  \foreach \y/\lbl/\gOne/\gTwo in {
    3.6/{$A_1$: $\bar{t}_k < \gamma_k \le \gamma_{k+1} \le \bar{t}_{k+1}$}/2.7/3.3,
    2.5/{$A_2$: $\gamma_k \le \bar{t}_k < \gamma_{k+1} \le \bar{t}_{k+1}$}/1.7/3.1,
    1.4/{$A_3$: $\bar{t}_k < \gamma_k \le \bar{t}_{k+1} < \gamma_{k+1}$}/2.9/4.3,
    0.3/{$A_4$: $\gamma_k \le \bar{t}_k < t_k < \bar{t}_{k+1} < \gamma_{k+1}$}/1.6/4.4
  }{
    \draw[thick, gray!70] (1.0, \y) -- (5.0, \y);
    \node[anchorpt] at (2.2, \y) {};
    \node[anchorpt] at (3.8, \y) {};
    \node[grampt] at (3.0, \y) {};
    \node[zeropt] at (\gOne, \y) {};
    \node[zeropt] at (\gTwo, \y) {};
    \node[anchor=west, font=\small] at (5.3, \y) {\lbl};
  }
  \node[font=\scriptsize, green!50!black] at (2.2, 4.05) {$\bar{t}_k$};
  \node[font=\scriptsize, blue!70!black] at (3.0, 4.05) {$t_k$};
  \node[font=\scriptsize, green!50!black] at (3.8, 4.05) {$\bar{t}_{k+1}$};
\end{tikzpicture}
\caption{Relative positions of consecutive counted ordinates $\gamma_k, \gamma_{k+1}$ (red circles) with respect to the anchor points $\bar{t}_k, \bar{t}_{k+1}$ (green dots) and the Gram point $t_k$ (blue diamond) in states $A_1$--$A_4$~\cite{Kapitonets2026a}.}
\label{fig:states_positions}
\end{figure}
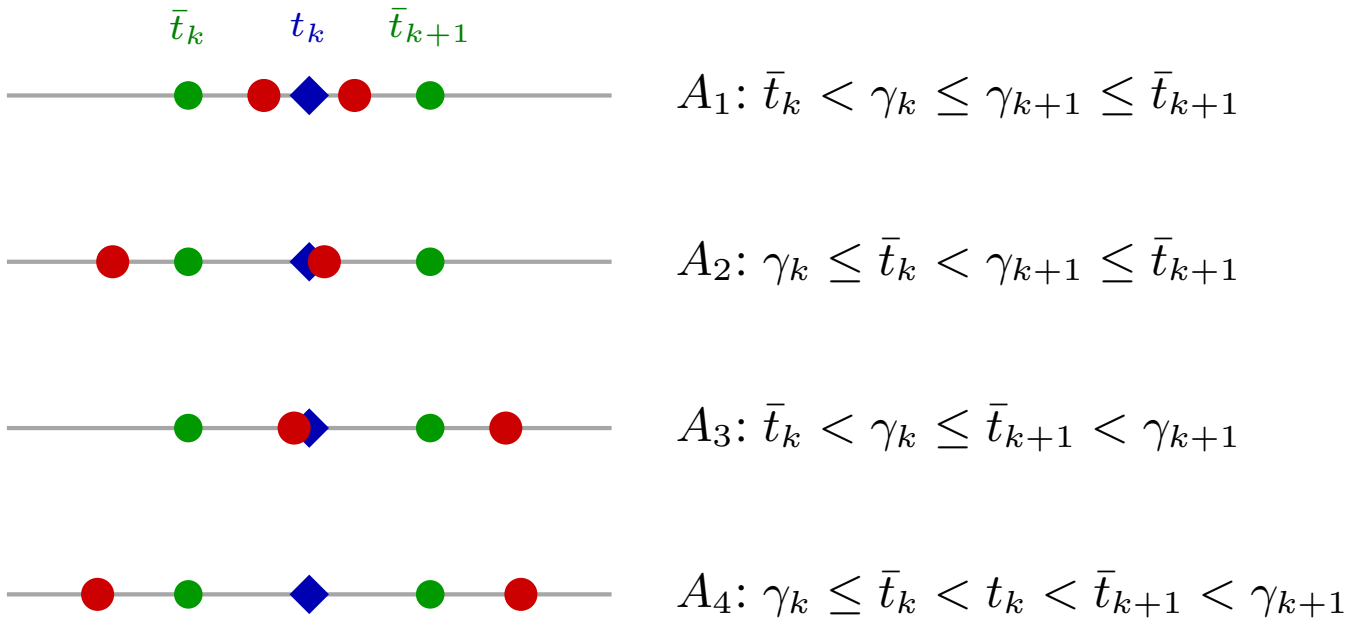

%исправление X_k,Y_k заменены на x, y
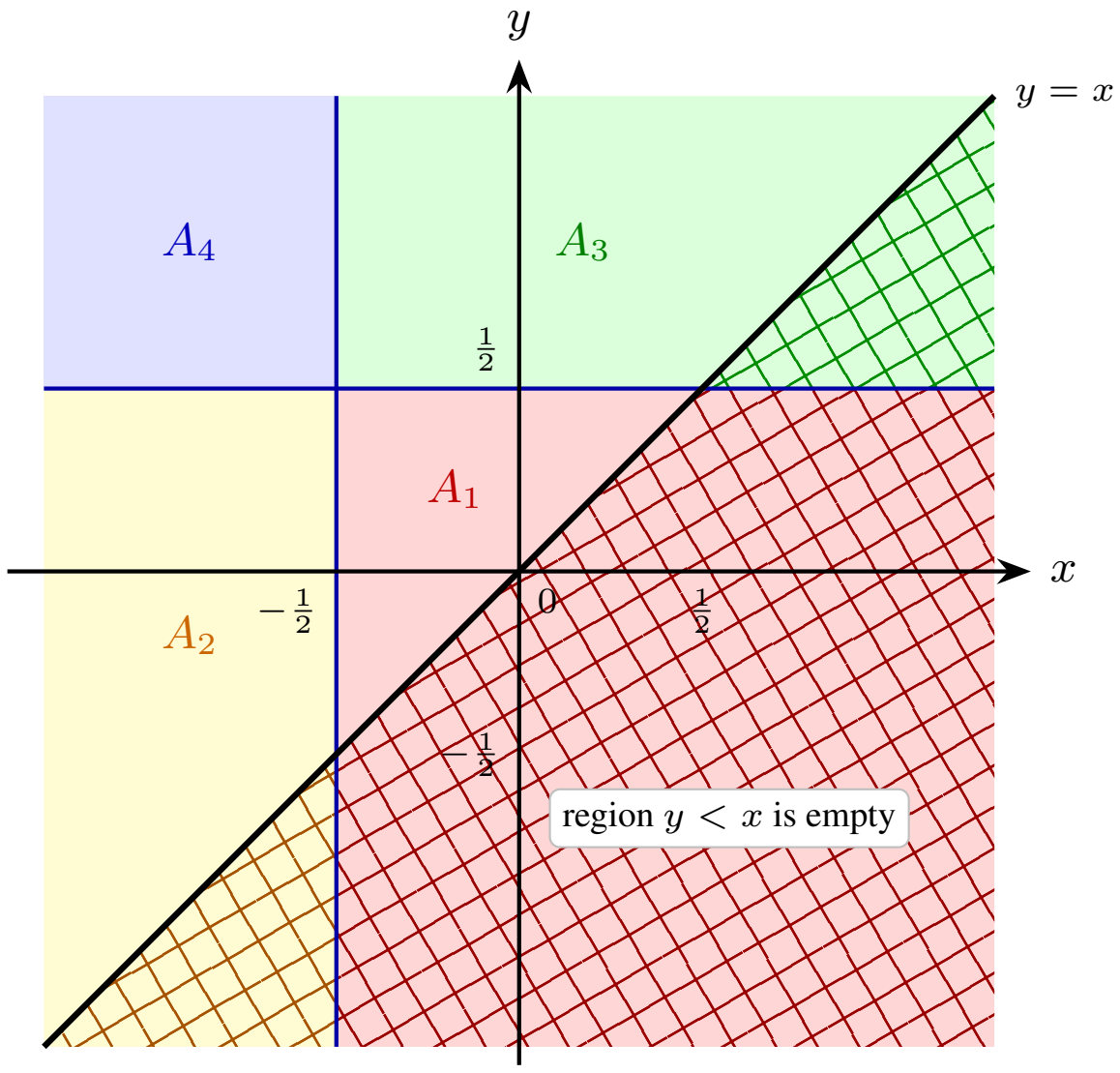
\begin{figure}[htbp]
\centering
\begin{tikzpicture}[>=Stealth, scale=1.25]
  % Стили крупной двойной штриховки (шаг 7pt, углы 45 и -45 градусов)
  \tikzset{
    crosshatch/.style 2 args={
      postaction={pattern={Hatch[angle=30, distance=7pt, line width=0.45pt]}, pattern color=#1},
      postaction={pattern={Hatch[angle=-60, distance=7pt, line width=0.45pt]}, pattern color=#1}
    }
  }

  % 1. Допустимая полуплоскость y >= x (сплошная заливка)
  % A4: x <= -0.5, y > 0.5
  \fill[blue!12] (-2.6, 1.0) rectangle (-1.0, 2.6);
  % A2: x <= -0.5, x <= y <= 0.5
  \fill[yellow!22] (-2.6, -2.6) -- (-1.0, -1.0) -- (-1.0, 1.0) -- (-2.6, 1.0) -- cycle;
  % A3: x > -0.5, y > 0.5, y >= x
  \fill[green!14] (-1.0, 1.0) -- (1.0, 1.0) -- (2.6, 2.6) -- (-1.0, 2.6) -- cycle;
  % A1: -0.5 < x <= y <= 0.5
  \fill[red!16] (-1.0, -1.0) -- (1.0, 1.0) -- (-1.0, 1.0) -- cycle;

  % 2. Запрещённая полуплоскость y < x (цветная заливка + крупная двойная штриховка)
  % Нижняя часть квадранта A2
  \fill[yellow!22, crosshatch={orange!65!black}{}] (-2.6, -2.6) -- (-1.0, -2.6) -- (-1.0, -1.0) -- cycle;

  % Нижняя часть квадранта A1
  \fill[red!16, crosshatch={red!60!black}{}] (-1.0, -2.6) -- (2.6, -2.6) -- (2.6, 1.0) -- (1.0, 1.0) -- (-1.0, -1.0) -- cycle;

  % Нижняя часть квадранта A3
  \fill[green!14, crosshatch={green!55!black}{}] (1.0, 1.0) -- (2.6, 1.0) -- (2.6, 2.6) -- cycle;

  % 3. Полные прямые x = -1/2 и y = +1/2 через всю область
  \draw[thick, blue!65!black] (-2.6, 1.0) -- (2.6, 1.0);
  \draw[thick, blue!65!black] (-1.0, -2.6) -- (-1.0, 2.6);

  % 4. Диагональ y = x (граница упорядоченности gamma_k <= gamma_{k+1})
  \draw[very thick, black] (-2.6, -2.6) -- (2.6, 2.6) node[right, font=\scriptsize] {$y = x$};

  % 5. Координатные оси через центр (0, 0)
  \draw[->, thick] (-2.8, 0) -- (2.8, 0) node[right, font=\small] {$x$};
  \draw[->, thick] (0, -2.7) -- (0, 2.8) node[above, font=\small] {$y$};

  % Подписи отсечек +-0.5 и 0
  \node[font=\scriptsize, below right] at (0, 0) {$0$};
  \node[font=\scriptsize, below left] at (-1.0, 0) {$-\frac{1}{2}$};
  \node[font=\scriptsize, below] at (1.0, 0) {$\frac{1}{2}$};
  \node[font=\scriptsize, left] at (0, -1.0) {$-\frac{1}{2}$};
  \node[font=\scriptsize, above left] at (0, 1.0) {$\frac{1}{2}$};

  % Метки допустимых областей (y >= x)
  \node[font=\bfseries\small, red!75!black] at (-0.35, 0.45) {$A_1$};
  \node[font=\bfseries\small, orange!80!black] at (-1.8, -0.35) {$A_2$};
  \node[font=\bfseries\small, green!50!black] at (0.35, 1.8) {$A_3$};
  \node[font=\bfseries\small, blue!75!black] at (-1.8, 1.8) {$A_4$};

  % Подпись для заштрихованной зоны y < x
  \node[font=\scriptsize, fill=white, inner sep=2.5pt, rounded corners=2pt, draw=gray!50] at (1.15, -1.35) {region $y < x$ is empty};
\end{tikzpicture}
\caption{Partition of the $(x,y)$-plane of normalized coordinates $X_k = \frac{\gamma_k - \bar{t}_k}{\bar{t}_{k+1} - \bar{t}_k} - \frac{1}{2}$ and $Y_k = \frac{\gamma_{k+1} - \bar{t}_{k+1}}{\bar{t}_{k+1} - \bar{t}_k} + \frac{1}{2}$ by the lines $x = -\frac{1}{2}$ and $y = \frac{1}{2}$ into the state quadrants $A_1$--$A_4$ (the cross-hatched half-plane $y < x$ is unattainable due to the ordering $\gamma_k \le \gamma_{k+1}$)~\cite{Kapitonets2026a}.}
\label{fig:probability_plane}
\end{figure}

From the zero sample, we computed the empirical frequencies $\pi_i$ of the pair $(X_k, Y_k)$ falling into the events $A_i$. The observed frequencies satisfy two exact symmetries:
\begin{itemize}
  \item $\pi_1 = \pi_4$,
  \item $\pi_2 = \pi_3$,
\end{itemize}
so that statistically there are only two distinct frequency groups rather than four.

The dependence of these frequencies on the zero ordinate height $t$ follows a logarithmic trend:
\[
  \pi_1(t) = \pi_4(t) = 0.22916 - 0.00184\ln t,
  \qquad R^2 = 0.83,
\]
\[
  \pi_2(t) = \pi_3(t) = 0.27106 + 0.00181\ln t,
  \qquad R^2 = 0.78.
\]

We now construct a probabilistic model describing the distribution of $(X_k, Y_k)$ and test its agreement with these empirical regularities.

\section{Conditional Probability of Ordinate Deviations Relative to an Anchor Interval}
\label{sec:conditional_prob}

The probabilities of the events $A_1, A_2, A_3, A_4$ are governed by conditional probabilities subject to the ordering constraint on zero ordinates. From the definitions of $X_k$ and $Y_k$, the inequality $\gamma_k \le \gamma_{k+1}$ is equivalent to
\[
  X_k \le Y_k,
\]
so only pairs $(x, y)$ in the half-plane
\[
  D = \{(x, y)\colon y \ge x\}
\]
are admissible; the hatched region in Fig.~\ref{fig:probability_plane} is excluded by the ordering of zeros.

Let $f$ and $F$ denote the probability density function and cumulative distribution function of $X$ and $Y$; as a first approximation, we assume $X$ and $Y$ to be independent and identically distributed with an even density $f$. We refer to this construction as the baseline approximation. The conditional probabilities of the four states take the form
\[
  \pi_i = P(A_i \mid D) = \frac{P(A_i \cap D)}{P(D)}, \qquad i = 1, \dots, 4.
\]
For independent continuous identically distributed random variables, the denominator equals one half:
\[
  P(D) = P(Y \ge X) = \frac{1}{2}.
\]

We evaluate the numerators explicitly. The region $A_1 \cap D$ is defined by $-1/2 < x < y \le 1/2$, whence
\[
  P(A_1 \cap D) = \int_{-1/2}^{1/2} f(x) \bigl( F(1/2) - F(x) \bigr) \, dx.
\]
The region $A_2 \cap D$ is defined by $x \le -1/2$ and $x < y \le 1/2$, so
\[
  P(A_2 \cap D) = \int_{-\infty}^{-1/2} f(x) \bigl( F(1/2) - F(x) \bigr) \, dx.
\]
The region $A_3 \cap D$ is defined by $x > -1/2$, $y > 1/2$, and $y > x$; integrating first over $y$, we obtain
\[
  P(A_3 \cap D) = \int_{1/2}^{\infty} f(y) \bigl( F(y) - F(-1/2) \bigr) \, dy.
\]
Finally, for $x \le -1/2$ and $y > 1/2$, the inequality $y > x$ holds automatically, so the event $A_4$ is unaffected by the truncation boundary:
\[
  P(A_4 \cap D) = F(-1/2) \bigl( 1 - F(1/2) \bigr).
\]

Accounting for the denominator $P(D) = 1/2$, the conditional probabilities become
\[
  \pi_1 = 2 \int_{-1/2}^{1/2} f(x) \bigl( F(1/2) - F(x) \bigr) \, dx,
  \qquad
  \pi_2 = 2 \int_{-\infty}^{-1/2} f(x) \bigl( F(1/2) - F(x) \bigr) \, dx,
\]
\[
  \pi_3 = 2 \int_{1/2}^{\infty} f(y) \bigl( F(y) - F(-1/2) \bigr) \, dy,
  \qquad
  \pi_4 = 2 F(-1/2) \bigl( 1 - F(1/2) \bigr).
\]
The identity $\pi_1 + \pi_2 + \pi_3 + \pi_4 = 1$ serves as a consistency check.

\subsection*{Symmetry of States $A_2$ and $A_3$}

Substituting $y = -x$ into the integral for $\pi_3$ and using the evenness of the density $f(-x) = f(x)$ together with $F(-x) = 1 - F(x)$, we obtain
\begin{align*}
  \pi_3 &= 2\int_{1/2}^{\infty} f(y) \bigl( F(y) - F(-1/2) \bigr) \, dy \\
  &= 2\int_{-\infty}^{-1/2} f(x) \bigl( F(-x) - F(-1/2) \bigr) \, dx \\
  &= 2\int_{-\infty}^{-1/2} f(x) \bigl( F(1/2) - F(x) \bigr) \, dx = \pi_2.
\end{align*}
Hence,
\[
  \pi_2 = \pi_3.
\]
Geometrically, the reflection $(x, y) \mapsto (-y, -x)$ maps $A_2 \cap D$ onto $A_3 \cap D$ while preserving both the half-plane $D$ and the joint distribution of $(X, Y)$.

\subsection*{Conclusions from the Baseline Approximation}

The empirical equality $\pi_2 = \pi_3$ is explained by the reflection symmetry of ordinate deviations around the anchor point. No other empirical features are captured by the independent baseline approximation.

In particular, the expressions for $\pi_1$ and $\pi_4$ are not linked by any algebraic identity—the equality $\pi_1 = \pi_4$ holds only for a specific value of the scale parameter. Moreover, the independent model does not account for the logarithmic variation of the frequencies with the ordinate height $t$.

Consequently, the baseline approximation must be refined to incorporate both the dependence between $X_k$ and $Y_k$ across consecutive steps and the dependence of the distribution parameters on height $t$.

\subsection*{Additional Transition Constraints Between States}

Consider the sequence of states generated by consecutive pairs of zero ordinates. Because adjacent pairs share a common ordinate, transitions between states are strictly constrained.

Between adjacent states $A_4$ and $A_1$, only states $A_3$ (denoted $A_3^{*}$) can occur, whereas between $A_1$ and $A_4$ only states $A_2$ (denoted $A_2^{*}$) can occur~\cite{Kapitonets2026a}, with each block $A_3^{*}$ or $A_2^{*}$ containing zero, one, or more consecutive repetitions:
\[
  A_4 \; (A_3^{*}) \; A_1 \; (A_2^{*}) \; A_4 \; (A_3^{*}) \; A_1 \; (A_2^{*}) \; A_4 \dots
\]

Transitions between $A_4$ and $A_1$ can occur directly, whereas passing from $A_3$ to $A_2$ must go through $A_1$, and passing from $A_2$ to $A_3$ must go through $A_4$ (Fig.~\ref{fig:states_graph}).

This grammar implies that states $A_1$ and $A_4$ strictly alternate: between any two occurrences of $A_1$ lies a unique occurrence of $A_4$, and vice versa, separated by possibly empty runs of $A_3^{*}$ and $A_2^{*}$. Thus, the counts of $A_1$ and $A_4$ in any long sequence differ by at most $1$, yielding exact equality of their asymptotic frequencies:
\[
  \pi_1 = \pi_4.
\]

Incorporating the transition grammar therefore accounts for both empirical frequency symmetries, $\pi_2 = \pi_3$ and $\pi_1 = \pi_4$. To capture the evolution of the probabilities with increasing height $t$, we next introduce parameters governing the run lengths of unidirectional shifts and the local variance of the process.

\subsection*{Direction-Reversal and Direction-Preserving Events. Model Parameters}

We assign clear dynamical roles to the four states:
\begin{itemize}
  \item States $A_1$ and $A_4$ represent \emph{direction-reversal events}: at these steps the regime switches, and subsequent zero ordinates shift in the opposite direction relative to the anchor grid.
  \item States $A_2$ and $A_3$ represent \emph{direction-preserving events}: the current shift direction is maintained, with $A_2$ corresponding to local expansion of inter-zero spacings and $A_3$ to local compression.
\end{itemize}

The state labeling was verified in two independent ways: via a synthetic benchmark sequence with known ground-truth states and by checking frequency symmetries—across all $42$ segments, $\pi_1 = \pi_4$ and $\pi_2 = \pi_3$ hold to within $10^{-4}$.

Each full cycle therefore consists of two direction-reversal events (one $A_1$ and one $A_4$) and two blocks of direction-preserving events containing on average $\lambda$ occurrences of $A_2$ and $\lambda$ occurrences of $A_3$. The mean cycle length is
\[
  L = 2 + 2\lambda,
\]
and the stationary state frequencies are given directly in terms of $\lambda$ by
\[
  \pi_1 = \pi_4 = \frac{1}{2 + 2\lambda}, \qquad
  \pi_2 = \pi_3 = \frac{\lambda}{2 + 2\lambda}.
\]

The frequency symmetries $\pi_1 = \pi_4$ and $\pi_2 = \pi_3$ admit a transparent interpretation: direction-reversal events, as well as expansion and compression events, balance one another on average, preserving the global zero density. Inverting the frequency relation recovers $\lambda$ from the measured frequency:
\[
  \lambda = \frac{1}{2\pi_1} - 1.
\]
For example, at $\sigma^2 \approx 0.1$ we observe $\pi_1 = 0.213$, which gives $\lambda = 1/0.426 - 1 = 1.34$ and $\pi_2 = \lambda/(2 + 2\lambda) = 0.287$, matching the empirical value.

While $\lambda$ specifies the mean block length, the mechanism governing block formation stems from the dependence between adjacent zero ordinates. Let
\[
  r = \operatorname{corr}\bigl(\operatorname{sign} u_k,\, \operatorname{sign} u_{k+1}\bigr)
\]
be the sign correlation of consecutive centered deviations. Since sign reversals occur in states $A_1$ and $A_4$ while sign preservation occurs in $A_2$ and $A_3$, $r$ is determined directly by the state frequencies:
\[
  r = (\pi_2 + \pi_3) - (\pi_1 + \pi_4) = 1 - 2(\pi_1 + \pi_4) = 1 - 4\pi_1,
\]
where the last equality uses $\pi_1 = \pi_4$. Let $q = \pi_1 + \pi_4 = 2\pi_1$ denote the one-step sign-reversal probability. Under a geometric run-length approximation (independent sign reversals with probability $q$), the mean number of direction-preserving steps per run equals
\[
  \lambda = \frac{1 - q}{q} = \frac{1 + r}{1 - r}.
\]

At $\sigma^2 \approx 0.1$, this yields $r = 1 - 4 \cdot 0.213 = 0.147$ and $\lambda = 1.147/0.853 = 1.34$, in agreement with observation. Note that $r$ characterizes one-step directional persistence rather than the detailed trajectory shape; moreover, the empirical standard deviation of run lengths is systematically below the geometric prediction, with the ratio $\operatorname{sd}/\operatorname{sd}_{\mathrm{geom}}$ increasing from $0.86$ to $0.95$ across the height range (indicating mild negative correlation between consecutive run lengths that diminishes with increasing height).

Notice that $\lambda$ and $r$ are linked by the one-to-one relation $\lambda = (1+r)/(1-r)$, representing a single degree of freedom in two complementary parameterizations: $r$ captures the correlation mechanism driving frequency shifts as $\sigma^2$ varies, whereas $\lambda$ quantifies the resulting lengthening or shortening of unidirectional runs.

To establish the functional dependence of $r$ and $\lambda$ on the variance, we compute for each segment of $50\,000$ zeros the empirical variance of centered deviations, which grows logarithmically with the segment zero index $x$:
\[
  \sigma^2(x) = 0.00226\ln x + 0.08145,
\]
alongside the boundary-state frequency
\[
  \pi_1(x) = 0.22917 - 0.00184\ln x.
\]
Substituting $\pi_1(x)$ into $r = 1 - 4\pi_1$ yields
\[
  r(x) = 1 - 4\pi_1(x) = 0.0833 + 0.00737\ln x,
\]
so the sign correlation increases from $r = 0.12$ at the start of the sample to $r = 0.19$ at the end: higher ordinate amplitudes correspond to less frequent direction reversals and longer unidirectional runs.

Eliminating $\ln x$ between $\sigma^2(x)$ and $r(x)$ produces a direct linear relation between sign correlation and local variance without any additional approximation:
\[
  r(\sigma^2) = \frac{0.00737}{0.00226}\,\sigma^2
  + \left(0.0833 - \frac{0.00737}{0.00226}\cdot 0.08145\right)
  = 3.21\,\sigma^2 - 0.176.
\]
Direct ordinary least squares regression across all $42$ segments yields the same coefficients within $2\%$ ($R^2 = 0.96$)—the tightest empirical law in our dataset (compared with $R^2 \approx 0.83$ for regressions against $\ln x$ alone). Thus, sign persistence is governed primarily by the local variance $\sigma^2$ rather than height directly.

Substituting $r(\sigma^2)$ into $L = 4/(1-r)$ and $\lambda = (1+r)/(1-r)$ gives
\[
  L(x) = \frac{4}{0.9167 - 0.00737\ln x}, \qquad
  \lambda(x) = \frac{1.0833 + 0.00737\ln x}{0.9167 - 0.00737\ln x},
\]
and in terms of the local variance,
\[
  L(\sigma^2) = \frac{4}{1.176 - 3.21\,\sigma^2}, \qquad
  \lambda(\sigma^2) = \frac{0.824 + 3.21\,\sigma^2}{1.176 - 3.21\,\sigma^2}.
\]

Hence all principal macroscopic descriptors of the state sequence—sign correlation, mean run length, and mean cycle length—follow directly from two empirical measurements: the local variance $\sigma^2$ and the state frequencies $\pi_i$ via $r = 1 - 4\pi_1$.

\section{Asymptotics of Deviations Relative to Anchor Points and Growth of Pattern Length}
\label{sec:asymptotics_template}

\begin{lemma}[Normalized displacement and variance]
\label{lem:displacement}
In units of the elementary Gram interval length, the deviation of the zero ordinate $\gamma_n$ from the Gram point $t_n$ is
\[
  d_n = \frac{(\gamma_n - t_n)\,\theta'(t_N)}{\pi},
\]
and its asymptotic statistics are given as follows: the mean is constant,
\[
  \mathbb{E}\,d_n = -\tfrac{1}{2},
\]
meaning that zeros are shifted on average toward the midpoint of the Gram interval $G_n = (t_{n-1}, t_n]$ (the pairing principle). The variance follows from M.~A.~Korolev's limit theorem (Theorem~\ref{thm:distribution}): the standardized quantity $e_n = (\gamma_n - t_n)\,\theta'(t_N)\sqrt{2/L}$, where $L = \log\log N$, is asymptotically standard normal. Since the mean of $d_n$ is constant, its contribution vanishes upon multiplication by $\sqrt{2/L}$ as $N \to \infty$, yielding
\[
  \operatorname{Var}[d_n] = \frac{L}{2\pi^2} =: \sigma^2.
\]
In Korolev's uncentered formulation, this constant shift is not explicitly isolated: by Lemma~\ref{lem:gamma-tn},
\[
  \gamma_n - t_n = \frac{\pi}{\theta'(t_N)}(\Delta_n + \varepsilon_n), \qquad |\varepsilon_n| < 1.01,
\]
where the systematic shift $-\tfrac{1}{2}$ is absorbed into the bounded remainder $\varepsilon_n$; normalizing by the Gram interval length separates it as an explicit distribution parameter.
\end{lemma}

\begin{lemma}[Anchor points and centered distribution]
\label{lem:reference-points}
Let the anchor points $\bar{t}_k$ be defined by $\theta(\bar{t}_k) = (k - \tfrac{3}{2})\pi$. Then
\[
  \bar{t}_k = t_k - \frac{\pi}{2\theta'(t_k)}\left(1 + O\!\left(\frac{1}{k\log k}\right)\right),
\]
and the normalized deviation relative to the anchor interval satisfies
\[
  \bar{q}_n = \frac{\gamma_n - \bar{t}_n}{\bar{t}_{n+1} - \bar{t}_n} = q_n + \tfrac{1}{2} + O\!\left(\frac{1}{n\log n}\right),
  \qquad
  \mathbb{E}\,\bar{q}_n = 0.
\]
Since $\bar{q}_n$ differs from $q_n$ by a constant shift and a negligible remainder, M.~A.~Korolev's moment and distribution theorems (Theorems~\ref{thm:even-moments} and~\ref{thm:distribution}) carry over directly to $\bar{q}_n$. Its asymptotic distribution is normal $\mathcal{N}(0, \sigma^2)$ with the same variance $\sigma^2 = L/(2\pi^2)$.
\end{lemma}

\begin{remark}[Comparison with M.~A.~Korolev's formulation]
\label{rem:korolev-comparison}
Both formulations—relative to Gram points $t_n$ and relative to anchor points $\bar{t}_n$—describe the same underlying stochastic process and differ only in whether the systematic shift is isolated as an explicit centering parameter or absorbed into an $O(1)$ remainder:
\[
  \gamma_n - t_n = \frac{\pi}{\theta'(t_N)}\,(\Delta_n + \varepsilon_n), \qquad \Delta_n = m - n, \quad |\varepsilon_n| < 1.01.
\]
The observable studied in~\cite{Korolev2012} is
\[
  e_n = (\gamma_n - t_n)\,\theta'(t_N)\sqrt{\frac{2}{L}} = \pi\,(\Delta_n + \varepsilon_n)\sqrt{\frac{2}{L}},
\]
where the factor $\pi$ reflects the normalized interval length $\pi/\theta'(t_N)$, while the integer deviation $\Delta_n$ and the fractional shift are combined in $\varepsilon_n$ (the bound $|\varepsilon_n| < 1.01$ naturally accommodates both the half-shift $-\tfrac{1}{2}$ and the local fluctuation $\theta_n \in [0, 1]$). For establishing the limiting distribution of $e_n$ as $L \to \infty$, separating the constant shift is unnecessary because after multiplication by $\sqrt{2/L}$ it decays as $O(L^{-1/2}) \to 0$.

Passing to Gram units $d_n = (\gamma_n - t_n)\theta'(t_N)/\pi = \Delta_n + \varepsilon_n$ and centering at the anchor points $\bar{t}_n$ places all terms on a common scale: the systematic component $-\tfrac{1}{2}$ is removed while the fluctuating component retains the standard limiting variance:
\[
  \operatorname{Var}\!\left[\pi\,d_n\sqrt{\frac{2}{L}}\right] = \pi^2 \cdot \frac{L}{2\pi^2} \cdot \frac{2}{L} = 1,
  \qquad
  \pi \cdot \left(-\tfrac{1}{2}\right)\sqrt{\frac{2}{L}} \to 0 \quad (L \to \infty).
\]
Thus both parameterizations are fully consistent, while centering at $\bar{t}_k$ renders the distribution symmetric around zero already at finite heights.
\end{remark}

\begin{theorem}[Asymptotic growth of the pattern $A_4(A_3^*)A_1(A_2^*)A_4$]
\label{th:pattern-length}
The mean length of the regular pattern $A_4(A_3^*)A_1(A_2^*)A_4$ grows without bound as the variance $\sigma^2$ increases.
\end{theorem}

\begin{proof}
As shown in the construction of special anchor Gram intervals~\cite{Kapitonets2026a}, every closed chain $A_4(A_3^*)A_1(A_2^*)A_4$ generates a special Gram interval $\bar{\mathcal{G}}_{k+1}^{(n)}$ whose length in normalized Gram units equals the number of zeros it contains: $\ell = n$. Hence the mean zero density across a pattern is identically equal to $1$, independent of $\sigma$.

Lemma~\ref{lem:displacement} sets the dispersion scale $\sigma^2 = L/(2\pi^2)$ with $L = \log\log N$, while Lemma~\ref{lem:reference-points} centers the distribution at zero mean relative to the anchor points. By Theorem~\ref{thm:distribution}, the local zero density profile within a special anchor Gram interval inherits a Gaussian shape of scale $\sigma$, centered at the midpoint of the interval and normalized to total mass $n$:
\[
  \rho(x) = \frac{n}{\sigma}\,\varphi\!\left(\frac{x - \ell/2}{\sigma}\right), \qquad \int \rho(x)\,dx = n,
\]
where $\varphi(u) = \frac{1}{\sqrt{2\pi}}e^{-u^2/2}$ is the standard normal density.

Performing the change of variables $y = (x - \ell/2)/\sigma$ brings the density profile into standard Gaussian form with constant prefactor $n/\sigma$. By definition of the pattern, the boundary events $A_4$ and the transition regions $A_3^*, A_2^*$ occur at fixed quantile thresholds in units of $\sigma$, so the normalized width of the pattern remains constant:
\[
  \frac{\ell}{\sigma} = c, \qquad \ell = c\,\sigma \qquad (c > 0).
\]
Consequently, $n = \ell = c\,\sigma$ increases strictly with $\sigma$, and therefore the length of the special anchor Gram interval grows without bound. \qedhere
\end{proof}

\begin{corollary}
\label{cor:scaling}
Combining Lemmas~\ref{lem:displacement} and~\ref{lem:reference-points}, for $L = \log\log N$ the mean pattern length scales as
\[
  \ell = \frac{c}{\pi}\sqrt{\frac{L}{2}} \;\sim\; \sqrt{\frac{1}{2}\log\log N},
\]
whereas the peak zero density at the center of the pattern, $\rho(\ell/2) = c/\sqrt{2\pi}$, is independent of $\sigma$.
\end{corollary}

\subsection*{Numerical Scaling Verification and Finite-Height Refinement}

To test Theorem~\ref{th:pattern-length} and Corollary~\ref{cor:scaling} empirically across all $42$ segments of the sample ($2.1 \times 10^6$ nontrivial zeros, Table~\ref{tab:empirical_segments}), we compared the mean cycle length $L_{\mathrm{mean}}$ with the local standard deviation $\sigma = \sqrt{s^2}$.

1. \textbf{Accounting for the discrete cycle-length quantum ($L = L_{\min} + c\,\sigma$).}
The ratio $L_{\mathrm{mean}}/\sigma$ remains highly stable across the entire sample range, with a mean of $14.6485 \pm 0.0748$ and a coefficient of variation $\mathrm{CV} = 0.51\%$ (range $[14.5006;\; 14.8950]$). At the same time, Spearman's rank test reveals a mild downward drift of $L_{\mathrm{mean}}/\sigma$ as $\sigma$ increases ($\rho = -0.6477$, $p < 10^{-5}$), reflecting the presence of a discrete minimum cycle length $L_{\min} > 0$. Introducing the affine refinement
\[
  L_{\mathrm{mean}} = L_{\min} + c\,\sigma
\]
completely eliminates any systematic trend in the residuals (the Spearman correlation between the residuals $L_{\mathrm{mean}} - L_{\min} - c\,\sigma$ and $\sigma$ is $\rho = 0.0831$, $p = 0.6010 > 0.05$). Linear regression yields self-consistent parameter estimates
\[
  L_{\min} = 0.900 \pm 0.120 \quad (\text{95\% bootstrap CI } [0.696;\; 1.074]),
  \qquad
  c = 11.941 \pm 0.381 \quad (R^2 = 0.961,\; p = 9.1 \times 10^{-30}).
\]

2. \textbf{Comparison with the $\sqrt{\ln\ln x}$ asymptotics and verification of the sign-reversal mechanism.}
Direct regression of the mean cycle length against $\sqrt{\ln\ln n}$ confirms the scaling law of Corollary~\ref{cor:scaling}:
\[
  L_{\mathrm{mean}} = 3.323\sqrt{\ln\ln n} - 0.494 \qquad (R^2 = 0.957,\; p = 5.1 \times 10^{-29}),
\]
where the excess of the empirical slope $3.323$ (bootstrap CI $[3.030;\; 3.499]$) over the limiting value $c/(\pi\sqrt{2}) = 2.688$ (ratio $1.236$) is explained by the finite height of the sample: over $n \le 2.1 \times 10^6$, the empirical variance $s^2(n) = 0.0569\ln\ln n - 0.0378$ ($R^2 = 0.997$) has not yet reached its asymptotic coefficient $1/(2\pi^2) \approx 0.0507$.

Additional control tests corroborate the physical mechanism of the model:
\begin{itemize}
  \item \emph{Surrogate control (random sign permutation):} across all $42$ segments, the magnitude of the $z$-score for the direction-reversal frequency $q = 2\pi_1$ exceeds $2$ (median $|z_q| = 40.75$), ruling out spurious persistence from independent noise.
  \item \emph{Height control:} the partial correlation between $r_{\mathrm{sign}}$ and $s^2$ controlling for $\ln n$ equals $0.616$ (bootstrap CI for the slope of $r \sim s^2$: $[2.938;\; 3.341]$), confirming that the frequency structure is governed primarily by local variance.
  \item \emph{Amplitude attenuation at block boundaries:} the mean value of $|u|$ at sign-block boundaries ($0.2393$) is systematically smaller than inside sign blocks ($0.2571$, ratio $0.930$), demonstrating that sign reversals occur via continuous zero crossings rather than abrupt jumps.
\end{itemize}

\begin{table}[htbp]
\centering
\caption{Empirical deviation statistics and symbolic dynamics indicators across representative sample segments ($2.1 \times 10^6$ zeros, segment size $50\,000$).}
\label{tab:empirical_segments}
\renewcommand{\arraystretch}{1.15}
\begin{tabular}{rcccccc}
\toprule
Segment midpoint $n$ & $s^2$ & $r_{\mathrm{sign}}$ & $r_1$ & $q = 2\pi_1$ & $L_{\mathrm{mean}}$ & $z_q$ \\
\midrule
$25\,001$    & $0.09294$ & $0.1191$ & $0.1443$ & $0.4405$ & $4.54$ & $-27.3$ \\
$275\,001$   & $0.10629$ & $0.1646$ & $0.2259$ & $0.4177$ & $4.79$ & $-35.5$ \\
$525\,001$   & $0.10919$ & $0.1813$ & $0.2401$ & $0.4094$ & $4.89$ & $-42.7$ \\
$775\,001$   & $0.11064$ & $0.1803$ & $0.2495$ & $0.4098$ & $4.88$ & $-42.1$ \\
$1\,025\,001$& $0.11189$ & $0.1832$ & $0.2544$ & $0.4084$ & $4.90$ & $-40.7$ \\
$1\,275\,001$& $0.11268$ & $0.1853$ & $0.2593$ & $0.4073$ & $4.91$ & $-40.2$ \\
$1\,525\,001$& $0.11332$ & $0.1875$ & $0.2628$ & $0.4062$ & $4.92$ & $-44.0$ \\
$1\,775\,001$& $0.11391$ & $0.1870$ & $0.2661$ & $0.4065$ & $4.92$ & $-41.9$ \\
$2\,075\,001$& $0.11457$ & $0.1934$ & $0.2685$ & $0.4033$ & $4.96$ & $-41.6$ \\
\bottomrule
\end{tabular}
\end{table}

\subsection*{Summary}

Within the proposed framework, we have established the following results:

\emph{From the probabilistic-combinatorial model.}
(1)~The frequency equality $\pi_2 = \pi_3$ follows from the reflection symmetry of ordinate deviations around the anchor point.
(2)~The equality $\pi_1 = \pi_4$ is a combinatorial consequence of the closed state cycle $A_4(A_3^{*})A_1(A_2^{*})A_4$.
(3)~The logarithmic growth of variance agrees with the Selberg--Korolev asymptotics~\cite{Selberg1946, Korolev2012}.
(4)~Positivity of sign correlation: the block structure explains $\pi_1 < 1/4$, and the identity $r = 1 - 4\pi_1$ links correlation to state frequencies for any run-length distribution.
(5)~The relations connecting sign correlation to mean block and cycle lengths,
\[
  \lambda = \frac{1+r}{1-r}, \qquad L = \frac{4}{1-r},
\]
hold for mean frequencies without requiring geometric run lengths, which enter as a simplifying approximation.

\emph{From the computational experiment ($2.1 \times 10^6$ zeros).}
(6)~A logarithmic growth trend for the sign correlation $r(t)$.
(7)~A tight linear relation between sign correlation and local variance,
\[
  r = 3.21\,\sigma^2 - 0.176 \quad \text{with} \quad R^2 = 0.96.
\]
Empirical checks of identities (4) and (5) across all $42$ segments confirm the consistency of the model at the level of segment averages.

\appendix
\newcounter{appitem}
\renewcommand{\theappitem}{A.\arabic{appitem}}
\makeatletter
\let\c@definition\c@appitem
\let\c@lemma\c@appitem
\let\c@theorem\c@appitem
\let\c@proposition\c@appitem
\let\c@corollary\c@appitem
\let\c@remark\c@appitem
\renewcommand{\thedefinition}{\theappitem}
\renewcommand{\thelemma}{\theappitem}
\renewcommand{\thetheorem}{\theappitem}
\renewcommand{\thecorollary}{\theappitem}
\renewcommand{\theremark}{\theappitem}
\makeatother

\section{Reference Materials}

\subsection{Gram's Law in the Theory of the Riemann Zeta Function}
\label{app:korolev}

This subsection summarizes the main results of~\cite{Korolev2012} used in the present paper.

\textbf{Notation.}
\begin{gather*}
  M = N^{27/82+\varepsilon}, \qquad
  L = \log\log N, \\
  \varkappa(a) = \frac{2^{a}}{\sqrt{\pi}}\,\Gamma\!\left(\frac{a+1}{2}\right), \qquad
  \varkappa(2k) = \frac{(2k)!}{k!}, \qquad
  \varkappa(2k+1) = \frac{2^{2k+1}}{\sqrt{\pi}}\,k!, \\
  A = e^{21}\,\varepsilon^{-1.5}, \qquad
  B = A^{2}e^{-8} = e^{34}\,\varepsilon^{-3},
\end{gather*}
where $\varepsilon$ is an arbitrarily small fixed constant, $0 < \varepsilon < 0.001$. The symbols $\theta, \theta_1, \theta_2, \theta_3$ denote complex numbers of modulus at most $1$.

\begin{definition}[cf.~\cite{Korolev2012}]
\label{def:Deltan}
For a given $n \ge 1$, let $m$ be the unique integer such that $t_{m-1} < \gamma_n \le t_m$, and set $\Delta_n = m - n$. The ordinate $\gamma_n$ satisfies Gram's law if and only if $\Delta_n = 0$.
\end{definition}

\begin{remark}
\label{rem:Delta-sym}
The integer deviation $\Delta_n$ is symmetric with respect to the elementary Gram interval $G_n = (t_{n-1}, t_n]$ in the sense that deviations in both directions ($m > n$ and $m < n$) are counted symmetrically.
\end{remark}

\begin{theorem}[cf.~Theorem~2, p.~74 in~\cite{Korolev2012}]
\label{thm:Korolev-max}
The following inequalities hold:
\[
  \max_{N < n \le N+M}(\pm\Delta_n)
  \ge c\left(\frac{\log N}{\log\log N}\right)^{1/3},
\]
where $c = c(\varepsilon) > 0$ is a constant. In particular, $\gamma_n$ deviates equally frequently in the negative and positive directions relative to the midpoint of $G_n = (t_{n-1}, t_n]$.
\end{theorem}

\begin{definition}
\label{def:qn}
Set $q_n = \dfrac{\gamma_n - t_n}{t_{n+1} - t_n}$, where $\gamma_n$ is the $n$-th counted zero ordinate of the zeta function in the critical strip.
\end{definition}

\begin{lemma}[cf.~Lemma~1, p.~73 in~\cite{Korolev2012}]
\label{lem:Delta-qn}
As $n \to +\infty$,
\[
  \Delta_n = q_n + \theta_n + O\!\left(\frac{\log n}{n}\right),
\]
where $0 \le \theta_n \le 1$ and the implied constant is absolute.
\end{lemma}

\begin{remark}
\label{rem:qn-asym}
The quantity $q_n$ is normalized at the right endpoint of $G_n = (t_{n-1}, t_n]$ (the Gram point $t_n$) and is therefore asymmetric about $t_n$: for $m < n$ and $m > n$, the offset is compensated by $\theta_n \in [0, 1]$, which accounts for the mean position inside $G_n$.
\end{remark}

\begin{lemma}[cf.~Lemma~7, p.~83 in~\cite{Korolev2012}]
\label{lem:gamma-tn}
For every $n$ with $N < n \le N+M$,
\[
  \gamma_n - t_n = \frac{\pi}{\theta'(t_N)}\,(\Delta_n + \varepsilon_n),
  \qquad |\varepsilon_n| < 1.01.
\]
\end{lemma}

\begin{remark}
\label{rem:eps-theta}
The remainder $\varepsilon_n$ combines the offset $-\theta_n$ from Lemma~\ref{lem:Delta-qn} with the error of replacing $\theta'(t_n)$ by $\theta'(t_N)$: $|\varepsilon_n| = |\theta_n + O(M/N)| < 1.01$.
\end{remark}

\begin{theorem}[cf.~Theorem~7, p.~83 in~\cite{Korolev2012}]
\label{thm:even-moments}
Let $k$ be an integer satisfying $1 \le k \le \sqrt{L}$. Then
\[
  \sum_{N < n \le N+M} (\gamma_n - t_n)^{2k}
  = \frac{\varkappa(2k)}{(2\theta'(t_N))^{2k}}\,ML^{k}
    \left(1 + 0.4\,\theta\,(4A\sqrt[6]{3})^{k}L^{-0.5}\right).
\]
In particular, for the standardized quantity $e_n = (\gamma_n - t_n)\,\theta'(t_N)\sqrt{\dfrac{2}{L}}$,
\[
  \sum_{N < n \le N+M} e_n^{2k}
  = \frac{(2k)!}{k!} \cdot \frac{M}{2^{k}}
    \left(1 + 0.4\,\theta\,(4A\sqrt[6]{3})^{k}L^{-0.5}\right).
\]
\end{theorem}

\begin{theorem}[cf.~Theorem~8, p.~83 in~\cite{Korolev2012}]
\label{thm:odd-moments}
Let $k$ be an integer satisfying $1 \le k \le \sqrt{L}$. Then
\[
  \left|\sum_{N < n \le N+M} (\Delta_n + \varepsilon_n)^{2k-1}\right|
  < \frac{3.7}{\sqrt{B}}
    \left(\frac{\pi}{\theta'(t_N)}\right)^{2k-1}(Bk)^{k}ML^{k-1},
\]
and, in particular,
\[
  \left|\sum_{N < n \le N+M} e_n^{2k-1}\right|
  < \frac{2.4}{\sqrt{B}}\,(Be\pi^{2})^{k}\,
    \frac{(2k-1)!}{k!}\,ML^{-0.5}.
\]
\end{theorem}

\begin{theorem}[cf.~Theorem~9, p.~83 in~\cite{Korolev2012}]
\label{thm:arbitrary-moments}
Let $a$ be a real number satisfying $0 < a < \dfrac{e\log L}{10A\log\log L}$. Then
\[
  \sum_{N < n \le N+M} |\gamma_n - t_n|^{a}
  = \frac{\varkappa(a)}{(2\theta'(t_N))^{a}}\,ML^{0.5a}
    \left(1 + \theta\,c_1\,(A^{-1}\log L)^{-\gamma}\right),
\]
where the constants $c_1$ and $\gamma$ may be taken as $97$ and $0.5a$ for $0 < a \le 1$, and as $2^{15.6}$ and $\dfrac{1}{2} + \left\{\dfrac{a-1}{2}\right\}$ for $a > 1$. In particular, for $a = 1$,
\[
  \sum_{N < n \le N+M} |\gamma_n - t_n|
  = \frac{2M}{\sqrt{\pi}} \cdot \frac{\sqrt{L}}{\log N}
    \left(1 + O\!\left((\log L)^{-0.5}\right)\right).
\]
\end{theorem}

\begin{remark}
\label{rem:eps-hidden}
When evaluating the even and odd moments of $(\Delta_n + \varepsilon_n)^m$ in Theorems~\ref{thm:even-moments}--\ref{thm:arbitrary-moments}, the contribution of the systematic shift contained in $\varepsilon_n$ is of order $O(L^{-1/2})$ relative to the leading term $L^k$ and is therefore absorbed into the remainder. At finite heights this shift remains noticeable and is removed by passing to the centered quantities $\bar{q}_n$ relative to the anchor points $\bar{t}_n$.
\end{remark}

\begin{theorem}[cf.~Theorem~10, p.~88 in~\cite{Korolev2012}]
\label{thm:distribution}
For the count $\nu(x)$ of integers $n$ ($N < n \le N+M$) satisfying $e_n = (\gamma_n - t_n)\,\theta'(t_N)\sqrt{\dfrac{2}{L}} \le x$, one has
\[
  \nu(x) = M\left(\frac{1}{\sqrt{2\pi}}
    \int_{-\infty}^{x} e^{-u^{2}/2}\,du\right)
    + \frac{\theta A}{\sqrt{L}}.
\]
\end{theorem}

\subsection{Indistinguishability of Power-Law and Logarithmic Models}
\label{app:slowly_varying}

Both competing functional forms—the power law $s^2(x)\sim x^{b}$ and the logarithmic trend $s^2(x)\sim \ln x$—belong to the same class of functions, namely the class $\mathcal{R}_0$ of slowly varying functions~\cite{Bingham1987}. This class is defined by asymptotic scale invariance: a measurable positive function $L\in\mathcal{R}_0$ varies more slowly than any power, i.e., $L(tx)/L(x)\to 1$ as $x\to\infty$ for every fixed $t>0$. The logarithm is the canonical representative of $\mathcal{R}_0$, while the power function $x^{b}$ degenerates into an element of $\mathcal{R}_0$ as $b\to 0$.

The mechanism behind the proximity of the two forms is elementary. Expanding $x^b$ in powers of $b\ln x$,
\[
  x^{b} = e^{b\ln x} = 1 + b\ln x + \tfrac{1}{2}(b\ln x)^{2} + \ldots,
\]
we see that for small $b$ the power function is tangent to the logarithm up to second-order terms in $b\ln x$. Consequently, on any \emph{finite} observation range where $b\ln x$ remains small, a power-law trend with small exponent and a logarithmic trend are fundamentally indistinguishable: increasing the sample size within a fixed interval of $x$ cannot separate them.

Our empirical fits across $N=42$ segment midpoints illustrate this tangency explicitly:
\[
\begin{aligned}
  s^2(x) &= 0.08404 \cdot x^{0.0212},
  && \mathrm{SSR}=1.12\cdot 10^{-4},\quad \mathrm{AIC}=-535.0, \\
  s^2(x) &= 0.08202 + 0.0022\,\ln x,
  && \mathrm{SSR}=1.33\cdot 10^{-4},\quad \mathrm{AIC}=-527.8.
\end{aligned}
\]
These parameter values satisfy the tangency relation $x^b \approx 1 + b\ln x$: the relative logarithmic slope $d\ln s^2/d\ln x = b_{\ln}/\overline{s^2} \approx 0.0022/0.082 \approx 0.027$ matches the empirical power exponent $b \approx 0.021$ within statistical uncertainty. Both regressions therefore capture the same underlying trend in two locally equivalent parameterizations. Distinguishing between them requires either extending the observation height by several orders of magnitude or appealing to the theoretical Selberg--Korolev growth law $\sigma^2 = \frac{1}{2\pi^2}\log\log N$~\cite{Selberg1946, Korolev2012}.

\subsection{Computational Verification Methodology}
\label{app:stat_methods}

For full reproducibility, we record the exact definitions of all statistical criteria applied across the $42$ consecutive sample segments ($M_{\mathrm{seg}} = 50\,000$ nontrivial zeros per segment, $n = 1, \dots, 2\,100\,000$, indexed by the segment midpoint $n$).

\begin{enumerate}
  \item \textbf{Centered normalized deviation $u_k$, cycle length $L_{\mathrm{mean}}$, and block-boundary amplitude.}
  For each zero ordinate $\gamma_k \in (\bar{t}_k, \bar{t}_{k+1}]$, the centered normalized shift relative to the midpoint of the anchor interval is defined by
  \[
    u_k = \frac{\gamma_k - \bar{t}_k}{\bar{t}_{k+1} - \bar{t}_k} - \frac{1}{2} = X_k.
  \]
  States $A_1, \dots, A_4$ are assigned according to the signs of consecutive pairs $(u_{k-1}, u_k)$, and the empirical mean cycle length $L_{\mathrm{mean}}$ is computed as the mean step distance between consecutive occurrences of state $A_4$ within the segment. For sign runs in $\{\operatorname{sign}(u_k)\}$, boundary samples comprise the adjacent pairs $(u_j, u_{j+1})$ straddling each sign-change position $j$, whereas interior samples comprise all indices $k$ separated by at least three steps from every sign change ($|k - j| \ge 3$ and $|k - (j+1)| \ge 3$). The mean magnitudes over these two sets are denoted $|u|_{\mathrm{bd}}$ and $|u|_{\mathrm{in}}$.

  \item \textbf{Surrogate control (random sign-permutation test).}
  Within each segment, we compute the observed direction-reversal frequency $q_{\mathrm{obs}} = 2\pi_1$. To test the null hypothesis of independent signs, we generate an ensemble of $N_{\mathrm{surr}} = 200$ random permutations of $\{\operatorname{sign}(u_k)\}$ inside the segment (preserving the exact counts of positive and negative deviations), evaluate the surrogate mean $\mu_{\mathrm{surr}}$ and standard deviation $\sigma_{\mathrm{surr}}$ of the reversal frequency, and compute the standardized statistic
  \[
    z_q = \frac{q_{\mathrm{obs}} - \mu_{\mathrm{surr}}}{\sigma_{\mathrm{surr}}}.
  \]

  \item \textbf{Partial correlation, $F$-test, and nonparametric bootstrap.}
  The partial correlation between $r_{\mathrm{sign}}$ and $s^2$ controlling for $\ln n$ is computed as the Pearson correlation between the ordinary least squares residuals of $r_{\mathrm{sign}}$ on $\ln n$ and $s^2$ on $\ln n$:
  \[
    \rho_{r,\, s^2 \cdot \ln n} = \frac{\rho_{r,\, s^2} - \rho_{r,\, \ln n}\,\rho_{s^2,\, \ln n}}{\sqrt{\bigl(1 - \rho_{r,\, \ln n}^2\bigr)\bigl(1 - \rho_{s^2,\, \ln n}^2\bigr)}}.
  \]
  The significance of the intercept $L_{\min}$ in the linear model $L_{\mathrm{mean}} = L_{\min} + c\,\sigma$ is tested via the one-factor $F$-statistic
  \[
    F = \frac{\mathrm{RSS}_0 - \mathrm{RSS}_1}{\mathrm{RSS}_1 / (N_{\mathrm{seg}} - 2)}
  \]
  with $(1,\; N_{\mathrm{seg}} - 2) = (1, 40)$ degrees of freedom, where $\mathrm{RSS}_1$ and $\mathrm{RSS}_0$ denote the residual sums of squares of the full model and the restricted through-origin model $L_{\mathrm{mean}} = a\,\sigma$. Two-sided $95\%$ confidence intervals ($2.5\%$ and $97.5\%$ quantiles) for regression slopes and $L_{\min}$ are obtained via nonparametric bootstrap~\cite{Efron1979} ($N_{\mathrm{boot}} = 1000$ resamples with replacement from the $N_{\mathrm{seg}} = 42$ segment estimates).

  \item \textbf{Akaike information criterion ($\mathrm{AIC}$)~\cite{Akaike1974}.}
  Competing trend parameterizations over $N_{\mathrm{seg}} = 42$ segments are compared via
  \[
    \mathrm{AIC} = N_{\mathrm{seg}} \ln\!\left(\frac{\mathrm{SSR}}{N_{\mathrm{seg}}}\right) + 2p,
  \]
  where $\mathrm{SSR} = \sum_{j=1}^{N_{\mathrm{seg}}} (y_j - \hat{y}_j)^2$ is the residual sum of squares and $p$ is the number of fitted model parameters.
\end{enumerate}

The statistical analysis script (\texttt{analyze\_zero\_deviations.py}) and the complete $42$-segment summary table (\texttt{theorem\_density\_test.csv}) are provided in the ancillary files accompanying this preprint.

\end{document}